\documentclass[12pt]{article}
\usepackage{amsmath,amssymb,latexsym}
\usepackage{eucal}
\usepackage{amsthm}

\usepackage{graphicx}
\usepackage{pdfpages}
\usepackage{here}
\newtheorem{thm}{Theorem}[section]

\newtheorem{lem}[thm]{Lemma}

\newcommand{\cA}{\mathcal{A}}

\newcommand{\cC}{\mathcal{C}}
\newcommand{\cM}{\mathcal{M}}
\newcommand{\cN}{\mathcal{N}}
\newcommand{\cP}{\mathcal{P}}
\newcommand{\cQ}{\mathcal{Q}}
\newcommand{\cR}{\mathcal{R}}

\newcommand{\tM}{\tilde{\mathcal{M}}}
\newcommand{\tN}{\tilde{\mathcal{N}}}
\newcommand{\tP}{\tilde{\mathcal{P}}}
\newcommand{\tR}{\tilde{\mathcal{R}}}

\DeclareMathOperator{\Ad}{Ad}

\DeclareMathOperator{\Int}{Int}

\DeclareMathOperator{\Sect}{Sect}

\DeclareMathOperator{\Mor}{Mor}

\usepackage{hyperref}

\begin{document}

\title{
Examples of irreducible subfactors of type III$_1$ with different type III and type II graphs
}
\author{Toshihiko MASUDA\footnote{The author is supported by Grant-in-Aid for Scientific Research (Grant No. 22K03341).
} \\
Faculty of Mathematics, Kyushu University \\
744, Motooka, Nishi-ku, Fukuoka 819-0395, Japan \\
E-mail: masuda@math.kyushu-u.ac.jp}

\date{}

\maketitle

\begin{abstract}
We use the Bisch-Haagerup construction and the results of Ellis and
Williams on central extensions of triangle groups to construct
irreducible subfactors of type III$_1$ whose type III and type II graphs
differ.
\end{abstract}

\section{Introduction}\label{sec:intro}
V. F. R. Jones \cite{J-ind} introduced the index for type II$_1$ subfactors, and H.
Kosaki \cite{Ko-ind} extended it to type III subfactors. The study of type III
subfactors can, to some extent, be reduced to the study of type II
subfactors and their automorphism groups. The type III and type II
(dual) principal graphs are important invariants of type III subfactors.
For type III subfactors with $0<\lambda\leq 1$, whether these
graphs differ is determined by the occurrence of modular
automorphisms among the sectors in the standard invariant \cite{Iz-graph}. For
the type III$_0$ case, see \cite{Iz-can2}.

For $0\leq \lambda <1$, there are many examples of irreducible, finite-depth
subfactors of type III$_\lambda$ with different type III and type II graphs 
\cite{Ko30, Ko-Lo, KoSa, Loi-auto}. 
When the standard invariant of a subfactor has suitable
discrete symmetries, such examples can be constructed by combining
those symmetries with the discrete decomposition of type III$_\lambda$ factors
for $\lambda \ne 1$ \cite{Co-thesis}.

One way to construct subfactors of type III$_1$ with different type III and
type II graphs is to consider locally trivial inclusions (see, e.g., \cite{Se-III1}).
These examples are reducible, so it is natural to ask whether
irreducible examples exist. By Izumi's characterization of when the
type III and type II graphs differ \cite{Iz-graph}, any such irreducible subfactor
must have infinite depth.

The Bisch-Haagerup construction \cite{Bi-HA} provides a way to obtain
subfactors of infinite depth. Let $\cP$ be a factor, and let $H$ and $K$ be finite
groups acting on $\cP$. If two actions are  chosen suitably, then 
the resulting subfactor 
$\cP^K\subset \cP\rtimes_\alpha H$ is of infinite depth. 
We use the results of Ellis and Williams \cite{EW-triangegroup} on central extensions of
triangle groups to obtain the desired examples as Bisch-Haagerup
subfactors.

\section{Preliminaries}\label{sec:pre}
For background on operator algebras, see \cite{Tak-book}. For the general theory
of subfactors, see \cite{EK-book}, and for type III subfactors, see \cite{Kosaki-seoul}. For sector
theory, see \cite{Iz-fusion, Iz-CuntsII}.
Throughout this article, all von Neumann algebras have separable preduals.

Let $\cP$ and  $\cQ$ be  factors, and let $\Mor_0(\cP,\cQ)$ denote the set of all unital homomorphisms 
from $\cP$ to $\cQ$ with finite index.
For $\rho,\sigma\in \Mor_0(\cP,\cQ)$, the intertwiner space $(\rho,\sigma)$ 
is defined by 
\[
 (\rho,\sigma)=\{T\in \cQ\mid T\rho(x)=\sigma(x)T, x\in \cP  \} .
\]
Let $\Sect(\cQ,\cP)=\Mor(\cP, \cQ)/\Int(\cQ) $, and $\Sect(\cP)=\Sect(\cP,\cP)$.
The equivalence class of $\rho$ in $\Sect(\cQ,\cP)$ is denoted by $[\rho]$.
We can then consider  four operation on sectors:
direct sum, decomposition into irreducibles, product, and conjugation.
See \cite{Iz-fusion}, \cite{Iz-CuntsII} for details.  

Let $\cN\subset \cM$ be a subfactor of type III  
with finite index, and $\iota :\cN\hookrightarrow \cM$ the inclusion map.
Then $\iota \bar{\iota}$ is the canonical endomorphism for $\cN\subset \cM$.
Let $\mathcal{C}_{\cM}$ be the set of  irreducible sectors that occur as  subsectors of $(\iota \bar{\iota})^n$, 
$n\in \mathbb{N}$. 

Let $\cN\subset \cM$ be a subfactor of type III$_1$ with finite index. Let 
$E:\cM\rightarrow \cN$ be the minimal conditional expectation, and let $\varphi$ be a normal semifinite weight on 
$\cM$ such that $\varphi\circ E=\varphi$. 
Taking  simultaneous crossed product  
by the modular automorphism group $\sigma^\varphi$ gives the following type II$_\infty$ subfactor
\[
 \tN\subset \tM:=\cN\rtimes_{\sigma^\varphi} \mathbb{R}\subset \cM\rtimes_{\sigma^\varphi} \mathbb{R}.
\]
We call the (dual) principal graph of the original inclusion its type III
(dual) principal graph and that of the continuous core inclusion its
type II (dual) principal graph.

Izumi characterized when the type III and type II graphs differ in terms
of the occurrence of modular automorphisms among the sectors in the
standard invariant. See \cite{Hiai-Pac}, \cite{Ko-msj} for related topics. 
\begin{thm}[{\cite[Theorem 3.5]{Iz-graph}}]\label{thm:izumi-graph}
Let $\cN\subset \cM$ be a subfactor of type III$_1$ with finite index.
Then type II graphs and type III graphs differ if and only if $\sigma^\varphi_t\in \mathcal{C}_{\cM}$ for some $t\ne 0$.
\end{thm}

\section{Construction of examples }

Let $l,m,n\in \mathbb{Z}$ with $|l|,|m|,|n|\geq 2$, and
define the countable discrete groups $G(l,m,n)$ and $\Delta(l,m,n)$ by 
\begin{align*}
 G(l,m,n)&=\langle a,b,z\mid a^l=b^m=1,\ (ab)^n=z,
                  \ [z,a]=[z,b]=1\rangle, \\
 \Delta(l,m,n)&=G(l,m,n)/ \langle z \rangle=\langle\bar a,\bar b\mid
 \bar a^l=\bar b^m=(\bar a\bar b)^n=1\rangle
\end{align*}
Here $\Delta(l,m,n)$ is the  triangle group with parameters $(l,m,n)$, and $G(l,m,n)$ is a central extension of $\Delta(l,m,n)$.

\begin{lem}\label{lem:group}
 Let $l,m,n $ be integers with $|l|^{-1}+|m|^{-1}+|n|^{-1}\leq 1$, and $\frac{n}{l}-\frac{n}{m}\ne 1$.
Then $z\in G(l,m,n)$ is of infinite order. 
\end{lem}
\noindent
\textbf{Proof.}
Let 
\[
 S(l,m,n):= \langle A,B \mid A^l=B^m=(AB^{-1})^n \rangle,
\]
and set $h =A^l=B^m=(AB^{-1})^n$.
The assumption $|l|^{-1}+|m|^{-1}+|n|^{-1}\leq 1$ implies that 
$S(l,m,n)$ and $\Delta(l,m,n)$ are infinite groups.
By \cite[Lemma 1]{EW-triangegroup}, $S(l,m,n)$ is a well-defined group, and 
$h$ has infinite order. Clearly $h$ is a central element of $S(l,m,n)$.

Let us define a group $\hat{S}$ by
\[
 \hat{S}=(S(l,m,n)\times\mathbb{R})/\langle(h,-1)\rangle.
\]
Here,  we regard  $\mathbb{R}$ as an additive group.
The subgroup generated by $(h,-1)$ is central in $S\times \mathbb{R}$ and is therefore
normal. The natural map from $S(l, m, n)$ to $\hat{S}$ is injective, so we identify
$S(l,m,n)$ with its image. We also embed $\mathbb{R}$ in $\hat{S}$ by sending $r$ to the
class of $(e,r)$. Indeed, if $(e,r) = (h^n, -n)$ for some $n\in \mathbb{Z}$, then the
infinite order of $h$ forces $n=0$ and hence $r=0$. For $r\in \mathbb{R}$, write $h^r$ for
the class of $(e,r)$. This agrees with the image of $h$ under the natural
embedding when $r=1$.

Let $a_0=Ah^{-\frac{1}{l}}$,  $b_0=B^{-1}h^{\frac{1}{m}}$.
Since $h^r$ is central in $\hat{S}$, we have
\[
 a_0^l=1,\qquad b_0^m=1,\qquad
 (a_0b_0)^n=(AB^{-1})^nh^{-\frac{n}{l}+\frac{n}{m}}=h^{1-\frac{n}{l}+\frac{n}{m}}
\]
The last element is central and has infinite order by the hypothesis of
Lemma \ref{lem:group}. It follows that the generator $z$ has infinite order in $G(l,m,n)$.
\hfill $\Box$

\medskip

The triples $(2,3,-6)$ and $(2,3,7)$ both satisfy the hypotheses of
Lemma \ref{lem:group}. The triangle group $\Delta(2,3,-6)$ is amenable, whereas $\Delta(2,3,7)$ is nonamenable. 
ChatGPT suggested the latter example.

We recall the invariants for actions of discrete groups on type III$_1$
factors (see, e.g., \cite{M-unif-Crelle}). Let $\cP$ be a type III$_1$ factor with continuous core
$(\cP,\tau,\theta)$. Let $\alpha$ be an action of a discrete group $G$, and let $\tilde{\alpha}$ be its
canonical extension. Define the normal subgroup $N_\alpha\subset G$ and the
$\mathbb{T}$-valued functions $\lambda_\alpha$, $\mu_\alpha$ and $c_\alpha$ as follows;
\begin{align*}
 N_\alpha&:=\{n\in G\mid \tilde{\alpha}_n=\Ad u_n \,\,\, u_n\in U(\tP)\} \\
 \lambda_\alpha(n,g)&:=\alpha_g(u_{g^{-1}ng})u_n^*,\,\,\, \mu_\alpha(m,n):=u_mu_nu_{mn}^*,\,\,\,
c_\alpha(n,t):=\theta_t(u_n)u_n^*.
\end{align*}
 Since $\tP$ is a factor, $\lambda_\alpha(n,g),\mu_\alpha(m,n),c_\alpha(n,t)\in \mathbb{T}$.
Moreover we have $c_\alpha(n,t+s)=c_\alpha(n,t)c_\alpha(n,s)$, and hence 
there exists $\nu_\alpha(n)\in \mathbb{R}$ such that $c_\alpha(n,t)=e^{-it\nu_\alpha(n)}$, and 
$\nu_\alpha $ is a $G$-equivariant homomorphism, i.e., $\nu_\alpha(mn)=\nu_\alpha(m)+\nu_\alpha(n)$, 
$\nu_\alpha(g^{-1}ng)=\nu_\alpha(n)$,
$m,n\in N_\alpha$, $g\in G$.
The functions $\lambda_\alpha$ and $\mu_\alpha$ depend on the choice of implementing
unitaries $u_n$. We therefore consider the equivalence class $\Lambda_\alpha:=[\lambda_\alpha,\mu_\alpha]$.
The triple $(N_\alpha,\Lambda_\alpha,\nu_\alpha)$ is an invariant of $\alpha$ under cocycle conjugacy.

The action $\alpha$ is free if and only if $\nu_\alpha$ is injective. In that case,
conjugation invariance of $\nu_\alpha$ implies that $N_\alpha$ is contained in the center
$Z(G)$.

\begin{lem}\label{lem:existenceaction}
 Let $\cR$ be the injective factor of type III$_1$, and fix $0\ne T\in \mathbb{R}$.
 Then there exists a free  
action  $\alpha$ of $G(l,m,n)$ on $\cR$ such that 
$N_\alpha=\langle z \rangle$, $\Lambda_\alpha=1$, $\nu_\alpha(z)=T$. 
\end{lem}
\noindent\textbf{Proof.} 
The subgroup  $\langle z \rangle$ is abelian and hence amenable. The existence of such
an action follows from \cite[Proposition 22]{KwST} (also see \cite[\S 6.1]{M-unif-Crelle}).  This
construction requires  only that  $\langle z \rangle$ is amenable.
\hfill$\Box$.

\begin{thm}\label{thm:example}
 Let $\alpha$ be as in Lemma \ref{lem:existenceaction}, and define $\cN\subset \cM$ by 
\[
 \cN\subset \cM:=\cR^K\subset \cR \rtimes_\alpha H,\,\,\,
K=\langle a \rangle\cong \mathbb{Z}/l\mathbb{Z},\,\, H=\langle b \rangle\cong \mathbb{Z}/m\mathbb{Z}.
\]
Then $\cN\subset \cM$ is an irreducible subfactor of type III$_1$  with $[\cM:\cN]=|lm|$, 
and its type III and type II graphs differ.
\end{thm}
\noindent
\textbf{Proof.} 
Since $\nu_\alpha$ is injective, $\alpha$ is a free action of $G(l,m,n)$.
Thus $\cN\subset \cM$ is irreducible \cite[Corollary 4.1]{Bi-HA}.

Let $E:\cM\rightarrow \cN$ be the canonical conditional expectation, and 
$\varphi$ be a faithful normal semifinite weight on $\cM $ with $\varphi=\varphi\circ E$.
Note that $[\alpha_z]=[\sigma^\varphi_T]$ in $\Sect(\cR)$. 
Let $\iota_H:\cR \hookrightarrow   \cR \rtimes_\alpha H$ be an inclusion map.
By \cite[Proposition 4.2]{Bi-HA} (see also \cite[Proposition 3]{KoHong-msj}), 
every 
element of $\mathcal{C}_{\cM}$ is 
a subsector of $\iota_H \alpha_g\overline{\iota}_H$ for some $g\in G(l,m,n)$. 
Then 
\[
 [\iota_H \alpha_z\overline{\iota}_H]=[ \iota_H \sigma^{\varphi }_T\overline{\iota}_H] 
=[\sigma^{\varphi }_T \iota_H \overline{\iota}_H] \succ [\sigma^{\varphi}_T].
\]

By \cite[Theorem 3.5]{Iz-graph}, 
the dual principal graphs of the original inclusion and its continuous
core differ. See also \cite[Theorem 16]{KoHong-msj} for the occurrence of
one-dimensional sectors in $\cC_{\cM}$.
\hfill$\Box$

\bigskip

We now examine how the principal graphs differ. Consider the
continuous core of the inclusion in Theorem \ref{thm:example}. The core inclusion is
canonically identified with $\tR^K\subset \tR\rtimes_{\tilde{\alpha}}H$,  where $\tilde{\alpha}$ is the canonical
extension of $\alpha$. The inner part of the extended action is $N_\alpha=\langle z \rangle$,  so the
extension induces an injective $\Delta(l,m,n)$-kernel on  the core of $\cR$ with
trivial 3-cocycle obstruction.

To describe the graphs of $\cN\subset \cM$, we recall the rules for constructing
them \cite{Bi-HA, KoHong-msj}.

Let $G$ be a discrete group generated by two finite subgroups $G_1$ and $G_2$.
Let $\beta$ be an injective $G$-kernel on a type III factor $\cP$ with trivial
3-cocycle obstruction, and suppose its restrictions to $G_1$ and $G_2$ are
genuine actions.
Let $\cA_1\subset \cA_2:=\cP^{G_1}\subset \cP\rtimes_\beta G_2$, $\iota_1: \cP^{G_1}\rightarrow \cP$, $\iota_2:\cP\rightarrow \cP\rtimes_\beta G_2$ be inclusion maps.
Set $\rho_1:=\overline{\iota_1}$, $\rho_2=\iota_2$.
Then any sector occurring in the standard invariant 
is a subsector of $\rho_i\alpha_g\overline{\rho_j}$ .

For $g,h\in G$, 
$\rho_i\alpha_g\overline{\rho_j}$ and  $ \rho_i\alpha_h\overline{\rho_j}$ are not disjoint
if and only if $G_igG_j=h$.
When this is the case, we actually have $[\rho_i\alpha_g\overline{\rho_j}]=
[\rho_i\alpha_h\overline{\rho_j}]\in \Sect(\cA_i,\cA_j)$. 
(See \cite[Proposition 4.2]{Bi-HA}, \cite[Lemma 1, 2]{KoHong-msj}.)

Arguing as in the proof of \cite[Theorem 6]{KoHong-msj}, we obtain the following
isomorphism:
\[
 (\rho_i\alpha_g\overline{\rho_j}, \rho_i\alpha_g\overline{\rho_j})\cong \mathbb{C}(G_i\cap g G_jg^{-1}).
\]

Thus, if the orders of $G_1$ and $G_2$ are relatively prime, the intertwiner
space is one-dimensional for $i\ne j$. If $G_i$ has prime order, the intertwiner
algebra is given by the following formula;
\[
 (\rho_i\alpha_g\overline{\rho_i}, \rho_i\alpha_g\overline{\rho_i})\cong
\left\{\begin{array}{ll}
 \mathbb{C}G_i=\ell^\infty (\hat{G}_i),&  \mbox{if } g \in N_G(G_i),\\
	\mathbb{C}1, & \mbox{if } g \not\in N_G(G_i), \\
       \end{array}\right.
\]
where $N_G(G_i)$ is the normalizer of $G_i$.
We have
\[
 N_{G(l,m,n)}(K)=\langle z,a\rangle, \,\,
 N_{G(l,m,n)}(H)=\langle z,b\rangle, \,\,
 N_{\Delta(l,m,n)}(K)=\langle \bar{a}\rangle, \,\,
 N_{\Delta(l,m,n)}(H)=\langle \bar{b}\rangle, 
\]
for   $G=G(l,m,n), \Delta(l,m,n)$ with $|l|^{-1}+|m|^{-1}+|n|^{-1}\leq 1$.

\begin{figure}[H]%
\includegraphics[scale=0.53, page=1]{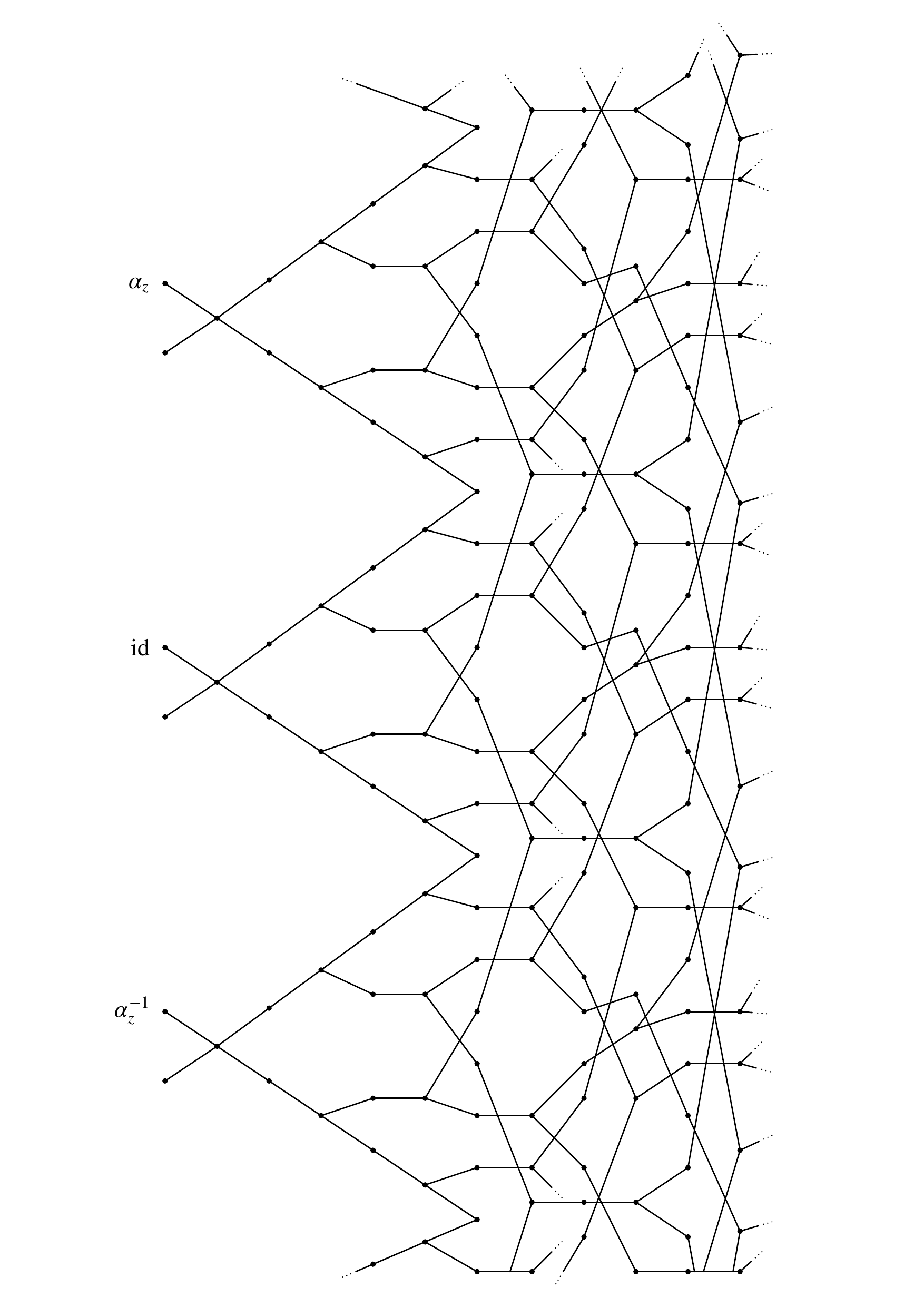}
\caption{Type III principal graph}
\label{fig:typeIII}
\end{figure}

\begin{figure}[H]
\includegraphics[scale=0.53,page=2]{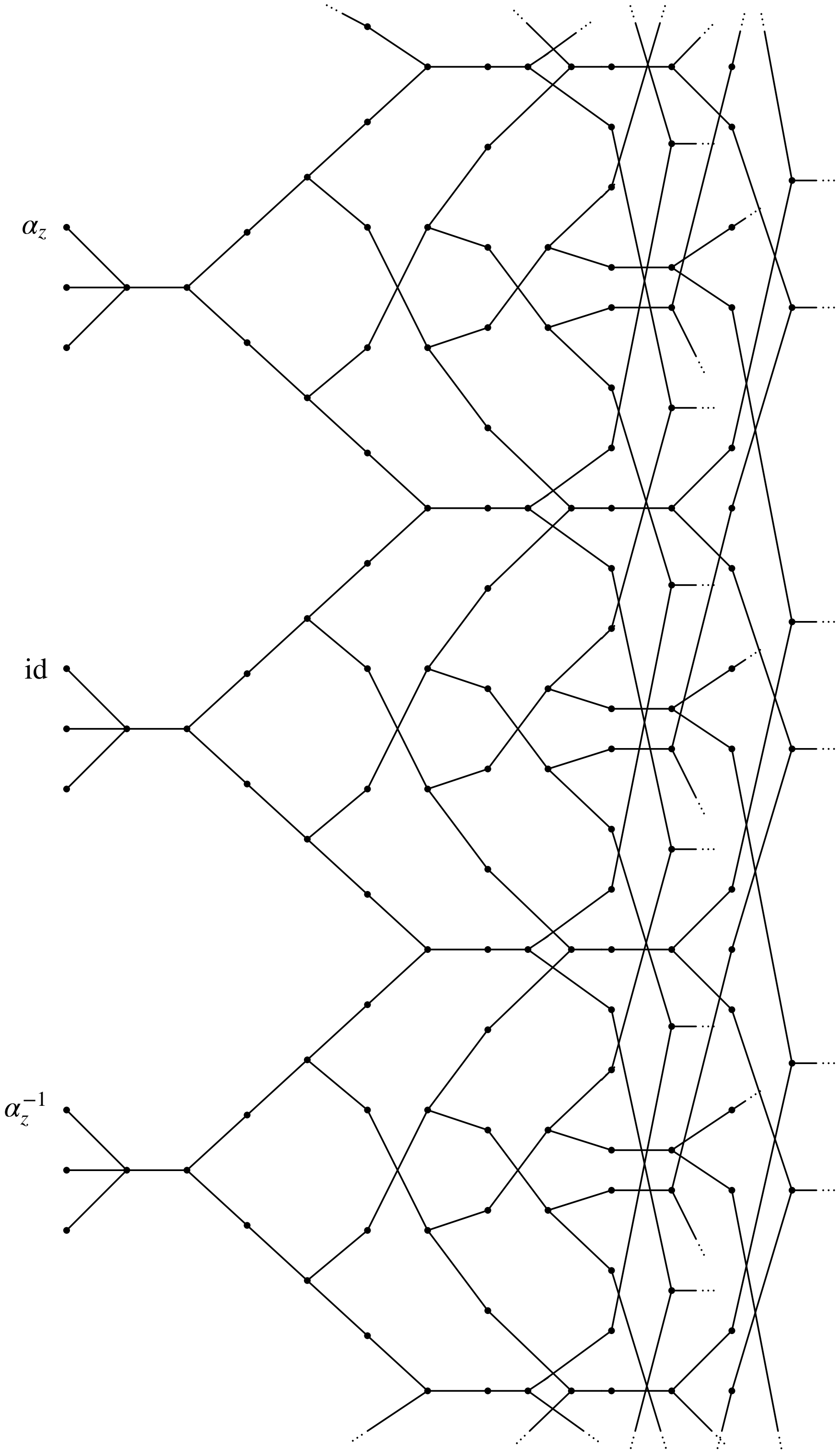}
\caption{Type III dual principal graph}
\label{fig:typeIIIdual}
\end{figure}

\begin{figure}[H]
 \includegraphics[scale=0.5,page=1]{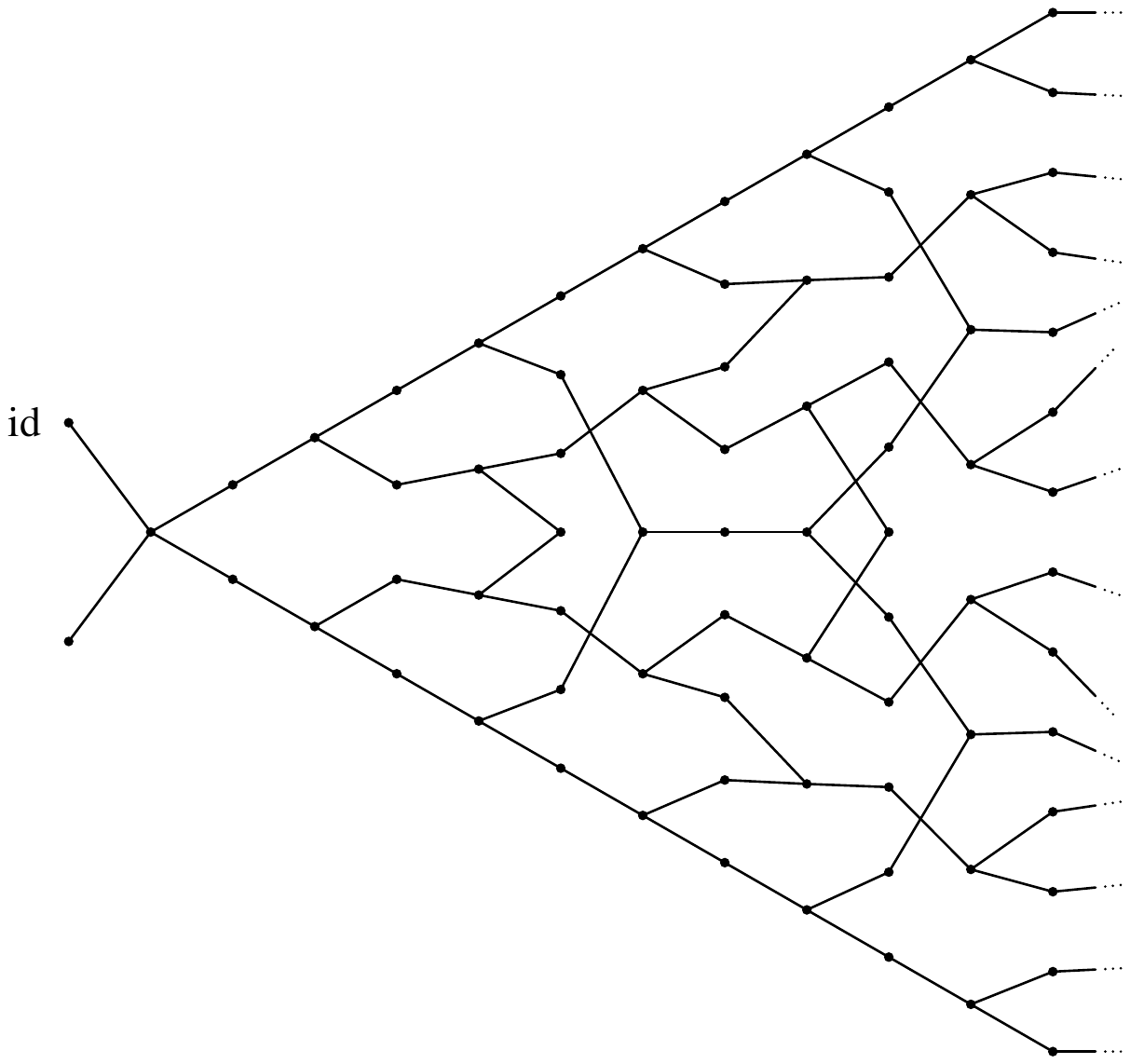}
\caption{Type II principal graph}
\label{fig:typeII}
\end{figure}

\begin{figure}[H]
\includegraphics[scale=0.5, page=2]{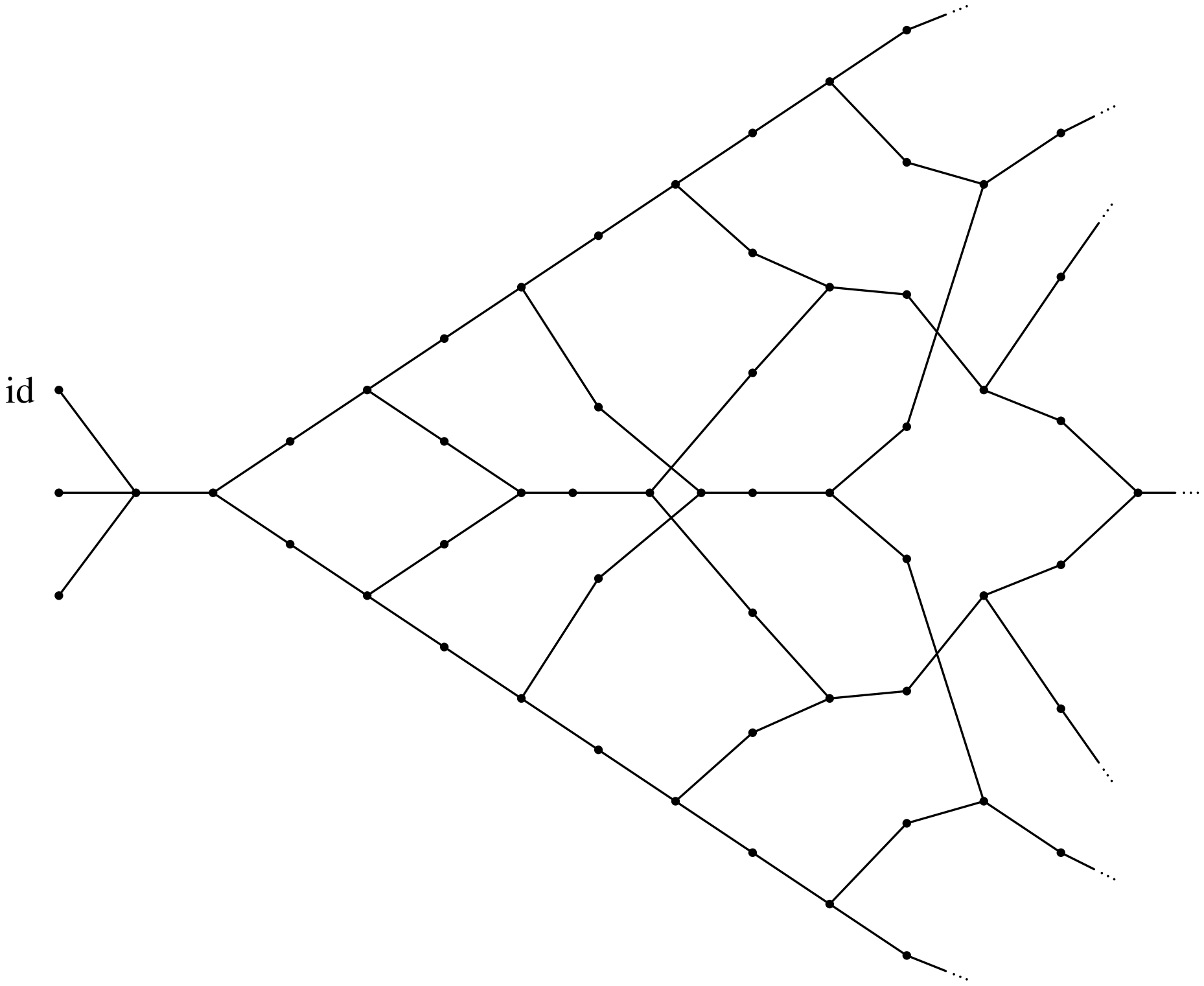}
\caption{Type II dual principal graph}
\label{fig:typeIIdual}
\end{figure}

Figures \ref{fig:typeIII}-\ref{fig:typeIIdual} show the type III and type II graphs for $(l, m, n) = (2, 3, -6)$. See also \cite[Fig. 9, Fig. 13]{Bi-HA}.

\noindent
\textbf{Acknowledgements.} Part of this research was carried out  whle  the author was  staying  in Tsurui Village, Hokkado,  in 2019.
He would like to thank  the people of Tsurui Village for their hospitality. \\

\noindent
\textbf{AI use statement.}
In discussions about possible examples, ChatGPT 6.1
suggested the main idea of Lemma \ref{lem:group}. Specifically, it proposed the
result and a proof for $(l, m, n) = (2, 3, 7)$. We verified the proof and
generalized the result to the form stated in Lemma \ref{lem:group}. We drew the
graphs in Figures \ref{fig:typeIII}-\ref{fig:typeIIdual} by hand and then used ChatGPT to produce
clean versions of them. We also used ChatGPT to proofread the
manuscript.

\ifx\undefined\bysame
\newcommand{\bysame}{\leavevmode\hbox to3em{\hrulefill}\,}
\fi


\end{document}